\documentclass[a4paper,notitlepage,twoside,reqno,11pt]{amsart}

\usepackage{bbm,pifont,latexsym,amssymb}
\usepackage{anysize}
\marginsize{3.4cm}{3.4cm}{3cm}{3cm}

\usepackage{dcolumn,indentfirst}
\usepackage[hypertexnames=false,bookmarksopen=true,linktocpage=true,pdfstartview={XYZ null null 1.25}]{hyperref}
\usepackage{amsmath,amssymb,amscd,amsthm,amsfonts,mathrsfs}
\usepackage{color,graphicx,xcolor,graphics,subfigure,extarrows,caption2}
\usepackage{titletoc}

\usepackage{autonum}

\newtheorem{thm}{Theorem}[section]
\newtheorem{lem}[thm]{Lemma}
\newtheorem{prop}[thm]{Proposition}

\newtheorem{thmx}{Theorem}

\newtheorem{thm1}{Theorem} 

\theoremstyle{definition}
\newtheorem*{defi}{Definition}

\newtheorem*{conj}{Conjecture}

\newcommand{\D}{\mathbb{D}}
\newcommand{\T}{\mathbb{T}}
\newcommand{\R}{\mathbb{R}}
\newcommand{\Z}{\mathbb{Z}}
\newcommand{\Q}{\mathbb{Q}}
\newcommand{\C}{\mathbb{C}}
\newcommand{\N}{\mathbb{N}}
\newcommand{\EC}{\widehat{\mathbb{C}}}

\newcommand{\MB}{\mathcal{B}}

\newcommand{\supp}{\textup{supp}}

\newcommand{\bt}{\boldsymbol t}

\newcommand{\ii}{\textup{i}}

\makeatletter\@addtoreset{equation}{section}\makeatother

\begin{document}

\author[Fei Yang]{Fei Yang}
\address{School of Mathematics, Nanjing University, Nanjing 210093, P. R. China}
\email{yangfei@nju.edu.cn}

\author[Qiuting Zhang]{Qiuting Zhang}
\address{School of Mathematics, Nanjing University, Nanjing 210093, P. R. China}
\email{zhangqt@smail.nju.edu.cn}

\title[Optimality of the Brjuno condition]{Optimality of the Brjuno condition for the sine, tangent and exponential families}

\begin{abstract}
Let $\alpha\in\mathbb{R}\setminus\mathbb{Q}$. We prove that each of the three maps
\begin{equation}
S_\alpha(z)=e^{2\pi i\alpha}\sin z, \quad T_\alpha(z)=e^{2\pi i\alpha}\tan z  \text{\quad and\quad}  E_\alpha(z)=e^{2\pi i\alpha}(e^z-1)
\end{equation}
is locally linearizable at the fixed point $0$ if and only if $\alpha$ is a Brjuno number. The sufficiency follows from the classical Brjuno theorem, while we establish the necessity for these three maps.
The exponential case answers a question posed independently by Rempe and Okuyama in the 2000s.
Our proof relies on quasiconformal surgeries, linearization criteria pioneered by P\'{e}rez-Marco, together with Yoccoz's optimality theorem for the local linearization of quadratic polynomials.
\end{abstract}



\date{\today}

\maketitle

\section{Introduction}

Let $f(z)=e^{2\pi i\alpha}z+O(z^2)$ be a nonlinear holomorphic germ defined in a neighborhood of $0$, where $\alpha\in\R\setminus\Q$ is an irrational number. We say that $f$ is \textit{locally linearizable} at the fixed point 0 if there exists a holomorphic function defined near $0$ which conjugates $f$ to the linear part $z\mapsto e^{2\pi\ii\alpha}z$ of $f$.
The local linearization of $f$ depends on the arithmetic properties of $\alpha\in\R\setminus\Q$.
Let $[a_0;a_1,a_2,\cdots,a_n,\cdots]$ be the continued fraction expansion of $\alpha$, where $a_0\in\Z$ is the integer part of $\alpha$ and $(a_n)_{n\geq 1}$ are positive integers. The rational numbers $a_0+p_n/q_n=[a_0;a_1,\cdots, a_n]$, $n\geq 1$, are convergents of $\alpha$, where $p_n$ and $q_n$ are coprime positive integers.
The \emph{Brjuno class} is defined as
\begin{equation}
\MB:=\Bigg\{\alpha\in \R\setminus\Q~\Big|~\sum_{n=1}^\infty \frac{\log q_{n+1}}{q_n}<+\infty\Bigg\}
\end{equation}
and each $\alpha\in\MB$ is called a \textit{Brjuno number}. It is well known that all Diophantine numbers are Brjuno and that they form a full-measure subset of the irrationals.

In 1942, Siegel proved that any holomorphic germ $f(z)=e^{2\pi i\alpha}z+O(z^2)$ with $\alpha\in\R\setminus\Q$ is locally linearizable at $0$ provided $\alpha$ is a Diophantine number \cite{Sie42}. Brjuno and R\"{u}ssmann independently proved the following result, which generalizes Siegel's result.

\begin{thm}[\cite{Brj71}, \cite{Rus67}]\label{thm:Brjuno}
If $\alpha\in\MB$, then any holomorphic germ $f(z)=e^{2\pi i\alpha}z+O(z^2)$ is locally linearizable at $0$.
\end{thm}

The maximal region in which $f$ is conjugate to $z\mapsto e^{2\pi i\alpha}z$ is a simply connected domain called the \textit{Siegel disk} of $f$ centered at $0$.
Yoccoz proved that the Brjuno condition is optimal for the local linearization of quadratic polynomials.

\begin{thm}[\cite{Yoc95}]\label{thm:Yoccoz}
If the quadratic polynomial $P_\alpha(z)=e^{2\pi\ii\alpha}z+z^2$ is locally linearizable at $0$, then $\alpha\in\MB$.
\end{thm}

Yoccoz's original proof is based on sector renormalization. Ch\'{e}ritat later gave a new proof of the necessity of the Brjuno condition for the local linearization of quadratic polynomials based on parabolic explosion \cite{Che04}, \cite{Che06b}.
Using this approach, Buff and Ch\'{e}ritat established the sharp upper bound of the size of the Siegel disks of quadratic polynomials conjectured by Yoccoz \cite{BC04}, \cite{BC06}, and they also obtained finer estimates for the size with Avila \cite{ABC04}.
After that, Buff and Ch\'{e}ritat gave a more elementary proof of the sharp bound based on Yoccoz's initial methods \cite{BC11}.
For further quantitative results on these bounds at rotation numbers of high type using near-parabolic renormalization, see \cite{CC15} and \cite{Che19}.

\medskip
In the 1980s, Douady raised the following conjecture \cite[p.\,162]{Dou87}.

\begin{conj}[Douady]
If a rational map $f(z)=e^{2\pi i\alpha}z+O(z^2)$ of degree at least two with $\alpha\in\R\setminus\Q$ is locally linearizable at $0$, then $\alpha\in\MB$.
\end{conj}

By applying Hartogs's extension theorem, P\'{e}rez-Marco proved that the Brjuno condition is optimal for the local linearization of \textit{structurally stable} polynomials \cite{Per93}.
In \cite{Gey19}, Geyer adapted Yoccoz's formal linearization method and proved that Douady's conjecture holds for \textit{Julia-saturated polynomials}, i.e., the polynomials for which the number of infinite tails of critical orbits in the Julia set equals the number of irrationally indifferent cycles. In particular, this class includes all related unicritical polynomials. See also \cite{Gey01}, \cite{Oku01} and \cite{BC11} for partial results.

Recently, Dudko, Luo and Zhang obtained a remarkable result that settles Douady's conjecture for all polynomials \cite{DLZ26}. Their proof is based on developing a multicritical pseudo-Siegel theory, which is a generalization of \cite{DL24}, and combining it with the recent result of Buff, Ch\'{e}ritat and Roesch on the size of bounded type Siegel disks of polynomials \cite{BCR26}.

\medskip
Besides rational maps, the necessity of the Brjuno condition for the local linearization was also conjectured for transcendental entire functions.

\begin{conj}[{\cite[p.\,16]{BH89}}]
If a transcendental entire function $f(z)=e^{2\pi i\alpha}z+O(z^2)$ with $\alpha\in\R\setminus\Q$ is locally linearizable at $0$, then $\alpha\in\MB$.
\end{conj}

Building on P\'{e}rez-Marco's method \cite{Per93} (see also \cite{Per01}), Geyer proved that the Brjuno condition is optimal for the local linearization of the transcendental entire function $f(z)=e^{2\pi i\alpha}ze^z$ \cite{Gey01}. Later, Okuyama extended Geyer's result to certain \textit{structurally finite} transcendental entire functions, i.e., the maps with the form $\int Pe^Q$, where $P$ and $Q$ are polynomials, and left the exponential family as ``the most fundamental case'' to be solved \cite{Oku05}.

In this paper, we consider the local linearization problem of some classical transcendental functions and prove the following results.

\begin{thmx}\label{thm:sin}
If $S_\alpha(z)=e^{2\pi i\alpha}\sin z$ is locally linearizable at $0$, then $\alpha\in\MB$.
\end{thmx}

\begin{thmx}\label{thm:tan}
If $T_\alpha(z)=e^{2\pi i\alpha}\tan z$ is locally linearizable at $0$, then $\alpha\in\MB$.
\end{thmx}

For early work on the sine family $z\mapsto\lambda\sin z$ with $\lambda\in\C\setminus\{0\}$, see \cite{DS02}. We also refer to \cite{Rem08}, \cite{Zha05}, \cite{Zha16} and \cite{YZZ25} for the study of the boundary of the Siegel disk of $S_\alpha$ and the local connectivity of the Julia set of $S_\alpha$.

The tangent family $z\mapsto\lambda\tan z$ with $\lambda\in\C\setminus\{0\}$ was firstly studied systemically in \cite{DK88}. See also \cite{Gey08} and \cite{CN21} for the study of the Siegel disk of $T_\alpha$.

\smallskip
We also obtain the following result for the exponential family.

\begin{thmx}\label{thm:exp}
If $E_\alpha(z)=e^{2\pi i\alpha}(e^z-1)$ is locally linearizable at $0$, then $\alpha\in\MB$.
\end{thmx}

Theorem \ref{thm:exp} not only answers Okuyama's question \cite[p.\,349]{Oku05}, but also confirms Rempe's conjecture partially raised earlier \cite[Conjecture 7.3.1, p.\,130]{Rem03}.
The Siegel disk of the exponential family $E_\alpha$ was also studied in \cite{Her85}, \cite{Rip94}, \cite{Rem04}, \cite{Rem08} and \cite{BF10}.

\medskip
\noindent\textbf{Remark.}
In the final stage of the preparation of this paper, we became aware of a preprint \cite{Gey26} by Geyer who announced a proof of the Brjuno optimality for the local linearization of all rational maps and structurally finite entire functions, which covers Theorem \ref{thm:exp} as a special case. However, our proof is completely different.

\medskip
\noindent\textbf{Idea of the proof.}
The main idea behind the proofs is that one can embed each considered map in Theorems \ref{thm:sin}, \ref{thm:tan} and \ref{thm:exp} in some non-trivial one-parameter family of linearizable maps $(f_t)_t$ such that the coefficients of $f_t$ are polynomials in $t$ whose degrees satisfy certain degree bounds. The idea was pioneered by P\'{e}rez-Marco \cite{Per93}, \cite{Per01} and then developed by Geyer \cite{Gey01}, \cite{Gey19} and Okuyama \cite{Oku01}, \cite{Oku05}.
To construct the uniformly linearizable family $f_t$, a classical approach is using quasiconformal surgery (\cite{Shi87}, \cite{BF14a}), by moving the position of some critical orbit in the Fatou set. However, the maps considered in this paper have no such orbit in the Fatou set. Hence we need to modify the arguments.

Taking the sine family $S_\alpha(z)=e^{2\pi i\alpha}\sin z$ as an example, a direct calculation shows that $S_\alpha$ has infinitely many critical points and exactly two critical values $\pm e^{2\pi i\alpha}$. We consider the \textit{semi-conjugacy} $\widetilde{S}(z)=e^{4\pi i\alpha}\sin^2\sqrt{z}$ of $S_\alpha$ under $z\mapsto z^2$, which is also an entire function. Then $\widetilde{S}$ has infinitely many critical points and exactly two critical values $e^{4\pi i\alpha}$ and $0$. If $S_\alpha$ is locally linearizable at $0$, then $\widetilde{S}$ is also. By a suitable quasiconformal surgery, we move the position of the critical value $0$ to other places in the Siegel disk and obtain a one-parameter family
\begin{equation}
\widetilde{S}_t(z)=e^{4\pi i\alpha} \sin^2\sqrt{z}+t(1-\cos\sqrt{z})^2,
\end{equation}
which is uniformly linearizable for all \(t\) in a sufficiently small disk about $0$ (by \textit{uniformly linearizable} we mean the Siegel disks have conformal radii uniformly bounded below, see Theorem \ref{thm:unif-Siegel-sin}).
We adapt the criteria pioneered by P\'{e}rez-Marco and developed by Geyer (see Theorem \ref{thm:Perez-Marco-Geyer}) to conclude that $P_{2\alpha}(z)=e^{4\pi\ii\alpha}z+z^2$ is locally linearizable at $0$. By Yoccoz's Theorem \ref{thm:Yoccoz}, we have $2\alpha\in\MB$. This is equivalent to $\alpha\in\MB$ (see Lemma \ref{lem:Brjuno-k}) and Theorem \ref{thm:sin} is proved.

For the tangent family $T_\alpha(z)=e^{2\pi i\alpha}\tan z$, the idea is similar. We consider the semi-conjugacy $\widetilde{T}(z)=e^{4\pi i\alpha}\tan^2\sqrt{z}$ of $T_\alpha$, which is also transcendental meromorphic. The map $\widetilde{T}$ has exactly one finite critical value at $0$ and we perform a suitable quasiconformal surgery to construct a one-parameter family $\widetilde{T}_t$ which is uniformly linearizable at $0$ (see Theorem \ref{thm:unif-Siegel-tan}). Applying Theorem \ref{thm:Perez-Marco-Geyer} and Yoccoz's Theorem \ref{thm:Yoccoz} again, we conclude that $\alpha\in\MB$ and Theorem \ref{thm:tan} holds. An interesting fact is that the proof relies on the necessity of the Brjuno condition of the sine family (Theorem \ref{thm:sin}).

For the exponential family $E_\alpha(z)=e^{2\pi i\alpha}(e^z-1)$, we have no semi-conjugacy as above and no critical orbit in the Fatou set to move. To apply a similar argument, we first perform a quasiconformal surgery in an immediate preimage of the Siegel disk of $E_\alpha$ and obtain a transcendental meromorphic function having exactly two critical points and two critical values in the Fatou set. Next we perform a quasiconformal surgery to move the two critical values and obtain a two-parameter family which is uniformly linearizable at $0$ (see Proposition \ref{prop:normal}). By a full rank argument, we prove that one can extract a one-parameter family $\widetilde{E}_t$  (see Theorem \ref{thm:unif-Siegel-exp}) and Theorem \ref{thm:Perez-Marco-Geyer} can still be applied. By Yoccoz's Theorem \ref{thm:Yoccoz}, we have $\alpha\in\MB$ and Theorem \ref{thm:exp} holds.

\medskip
\noindent\textbf{Organization of the paper.}
In Section \ref{sec:Perez-Marco}, we give the linearization criterion (Theorem \ref{thm:Perez-Marco-Geyer}) and reduce Theorems \ref{thm:sin}, \ref{thm:tan} and \ref{thm:exp} to Theorems \ref{thm:unif-Siegel-sin}, \ref{thm:unif-Siegel-tan} and \ref{thm:unif-Siegel-exp}, which concern the existence of one-parameter families which are uniformly linearizable.
In Section \ref{sec:sin}, we study the properties of the semi-conjugacy $\widetilde{S}$ of the sine family and perform a quasiconformal surgery to prove Theorem \ref{thm:unif-Siegel-sin}.
In Section \ref{sec:tan}, we study the properties of the semi-conjugacy $\widetilde{T}$ of the tangent family and perform a quasiconformal surgery to prove Theorem \ref{thm:unif-Siegel-tan}.
In Section \ref{sec:exp}, we perform two quasiconformal surgeries on the exponential family and prove Theorem \ref{thm:unif-Siegel-exp}.

\medskip
\noindent\textbf{Notation.}
We use $\N$, $\N^+$, $\Z$, $\Q$, $\R$ and $\C$ to denote the set of all natural numbers, positive integers, integers, rational numbers, real numbers and complex numbers, respectively. The Riemann sphere is denoted by $\EC=\C\cup\{\infty\}$.
Let $\D(a,r)=\{z\in\C:|z-a|<r\}$ be the Euclidean disk centered at $a\in\C$ with $r>0$. For short, we denote $\D_r:=\D(0,r)$ and $\T_r:=\partial\D_r$. In particular, $\D:=\D_1$ is the unit disk and $\T:=\partial\D$ is the unit circle.
For a holomorphic germ $f(z)=\sum_{n\geq 0}a_n z^n$ with $a_n\in\C$, we use $[z^n]f$ to denote the coefficient $a_n$ of the $n$-th term.

\medskip
\noindent\textbf{Acknowledgments.}
This work was supported by NSFC (Grant No. 12571093).

\medskip
\noindent\textbf{Use of AI.}
The quasiconformal surgeries underlying the main arguments of this paper were designed by the authors. ChatGPT was used to assist with some lengthy calculations, to develop and draft parts of the proofs, and to check the manuscript for spelling errors. The authors have carefully checked the entire manuscript and verified all mathematical arguments and calculations.

\section{Linearization criterion and main results}\label{sec:Perez-Marco}

In this section, we give a uniform linearization criterion and reduce Theorems \ref{thm:sin}, \ref{thm:tan} and \ref{thm:exp} to three theorems concerning the existence of one-parameter meromorphic families which are uniformly linearizable.

\subsection{The linearization criterion}

A subset $E\subset\C$ is called \textit{polar} if and only if it has zero logarithmic capacity. Such a set has planar Lebesgue measure $0$ (see, e.g., \cite[Corollary 3.2.4, p.\,56]{Ran95}).
We first formulate the following result which combines the one-parameter case of \cite[Remark 4]{Per01} and \cite[Proposition 3.5]{Gey19}.

\begin{thm}\label{thm:Perez-Marco-Geyer}
Let $\Omega=\{t\in\C:|t-t_0|<r_0\}$ with $r_0>0$ and let $\alpha\in\mathbb R\setminus\mathbb Q$. For each $t\in \Omega$, let
\[
 f_t(z)=e^{2\pi i\alpha} z+\sum_{n\ge2}a_n(t)z^n
\]
be a holomorphic germ at $0$. Suppose that the $a_n$ are polynomials in $t$ satisfying $\deg a_n\le D(n-1)$ for a constant $D>0$ independent of $n$, with $\deg 0=-\infty$. Let
\begin{equation}\label{equ:E-polar}
E:=\{t\in\Omega:f_t \text{ is locally linearizable at }0\}.
\end{equation}
Then
\begin{enumerate}
\item exactly one of the following holds: $E$ is polar or $E=\Omega$, and in the latter case the radii of convergence of the normalized linearizing series have a positive lower bound on each compact subset of $\Omega$;
\item suppose in addition that $\deg a_2=1$ and $\deg a_n<n-1$ for every $n\ge3$. If $E$ is nonpolar, then $P_\alpha(z)=e^{2\pi i\alpha} z+z^2$ is locally linearizable at $0$ and $\alpha\in\MB$.
\end{enumerate}
\end{thm}

\begin{proof}
After an affine change of parameter if necessary, without loss of generality, we assume that $\Omega=\D$.
Let $H_t(\zeta)=\sum_{n\ge1}h_n(t)\zeta^n$ with $h_1(t)=1$ be a normalized formal series satisfying
\begin{equation}
f_t(H_t(\zeta))=H_t(e^{2\pi i\alpha} \zeta).
\end{equation}
This is equivalent to
\begin{equation}
\sum_{n\geq 2} (e^{2n\pi i\alpha}-e^{2\pi i\alpha})h_n(t)\zeta^n=\sum_{k\geq 2}a_k(t)\Big(\sum_{j\geq 1}h_j(t)\zeta^j\Big)^k.
\end{equation}
Comparing coefficients of $\zeta^n$ of the above equation, for $n\ge2$ we have
\begin{equation} \label{equ:rec}
(e^{2n\pi i\alpha}-e^{2\pi i\alpha})h_n=
\sum_{k=2}^{n}a_k\sum_{\substack{j_1+\cdots+j_k=n\\j_i\ge1}}
h_{j_1}\cdots h_{j_k}.
\end{equation}
Since $\alpha$ is irrational, we have $e^{2n\pi i\alpha}-e^{2\pi i\alpha}\ne0$ for $n\ge2$. Also, every $j_i$ on the right is strictly less than $n$, because $k\ge2$ and all the $j_i$ are positive. Thus \eqref{equ:rec} uniquely determines the normalized formal series, and induction shows that each $h_n$ is a polynomial in $t$. Assuming $\deg h_j\le D(j-1)$ for $j<n$, each summand on the right of \eqref{equ:rec} has degree at most
\[\label{equ:bound-deg}
 D(k-1)+D\sum_{i=1}^k(j_i-1)=D(k-1)+D(n-k)=D(n-1).
\]
Hence $\deg h_n\leq D(n-1)$.

\medskip
(a) Note that $t\in E$ if and only if $H_t$ has positive radius of convergence. This is equivalent to $|h_n(t)|\le M^{n-1}$ for all $n\ge2$ and some $M\ge1$ that may depend on $t$. Since the closed disks of radii $1-1/j$ exhaust $\D$, we have $E=\bigcup_{j\ge2}K_j$, where
\[
 K_j=\{t\in\D:|t|\le1-1/j,\ |h_n(t)|\le j^{n-1}\text{ for every }n\ge2\}.
\]
Note that each $K_j$ is compact. If $E$ is nonpolar, then some $K:=K_J$ is also nonpolar, since a countable union of polar sets is polar \cite[Corollary 3.2.5, p.\,57]{Ran95}. On this $K$ we have the uniform bound
\begin{equation}
\|h_n\|_K:=\sup_{t\in K}|h_n(t)|\le J^{n-1}.
\end{equation}

By Bernstein's lemma (see \cite[Theorem 5.5.7, p.\,156]{Ran95}), for any nonzero polynomial $p$, we have
$|p(z)|\leq \|p\|_K\cdot e^{\deg(p)g_U(z,\infty)}$ for $z\in U\setminus\{\infty\}$,
where $U$ is the component of $\EC\setminus K$ containing $\infty$ and $g_U(z,\infty)$ is the Green function of $U$ with singularity $\infty$.
We also define $g_U(z,\infty)=0$ for any $z\in\EC\setminus U$.
Fix a nonempty compact set $L\subset\D$. Denote $M':=\sup_{z\in L}g_U(z,\infty)<\infty$ and $B=B(K,L):=e^{M'}\ge1$. By the maximum modulus principle, $\|p\|_L\le B^{\deg p}\|p\|_K$. Applying this with $p=h_n$ (the case $h_n\equiv0$ being trivial), we have
\begin{equation}
 \|h_n\|_L\le (JB^D)^{n-1}. \label{bound}
\end{equation}
Hence the radius of convergence of $H_t$ is at least $(JB^D)^{-1}$ for all $t\in L$. As $L$ was arbitrary, we have $E=\D$ and the radii have the asserted lower bound on every compact subset. This proves (a).

\medskip
(b) Assume further $\deg a_2=1$ and $\deg a_n<n-1$ for every $n\ge3$ and that $E$ is nonpolar. Thus we take $D=1$ in the degree bounds above. Write $a_2(t)=a+ct$ with $c\ne0$, and set $b_n:=[t^{n-1}]h_n(t)$, which is the coefficient of the term $t^{n-1}$ of the polynomial $h_n$. Since $h_1(t)=1$ and $(e^{4\pi i\alpha}-e^{2\pi i\alpha})h_2(t)=a_2(t)$, we have $b_1=1$ and $b_2=c/(e^{4\pi i\alpha}-e^{2\pi i\alpha})$. For $k\ge3$, each corresponding term in \eqref{equ:rec} has degree strictly less than $(k-1)+(n-k)=n-1$ (compare \eqref{equ:bound-deg}) and therefore contributes nothing to $[t^{n-1}]$. When $k=2$, the constant term $a$ of $a_2(t)$ likewise contributes nothing: each product $h_jh_{n-j}$ has degree at most $(j-1)+(n-j-1)=n-2$, because the degrees of the two factors are at most $j-1$ and $n-j-1$, respectively. The coefficient of $t^{n-2}$ in the product $h_jh_{n-j}$ is $b_jb_{n-j}$. Thus for $n\geq 2$, we have
\[
 (e^{2n\pi i\alpha}-e^{2\pi i\alpha})b_n=c\sum_{j=1}^{n-1}b_jb_{n-j}.
\]
This is the coefficient recursion for the formal identity $Q(H(\zeta))=H(e^{2\pi i\alpha} \zeta)$, where $Q(\zeta)=e^{2\pi i\alpha} \zeta+c\zeta^2$ and $H(\zeta)=\zeta+\sum_{n\ge2}b_n\zeta^n$. To prove the convergence, fix $0<r<1$ and apply \eqref{bound} to the parameter circle $L=\{t\in\D:|t|=r\}$. By Cauchy's integral formula, we have
\[
 |b_n|\le r^{-(n-1)}\|h_n\|_L\le (JB/r)^{n-1}.
\]
Hence $H$ has positive radius of convergence. As $H'(0)=1$, it is locally invertible and gives an analytic linearization of $Q$. By Theorem \ref{thm:Yoccoz}, this proves (b) since $Q$ is linearly conjugate to the quadratic polynomial $P_\alpha(z)=e^{2\pi i\alpha} z+z^2$.
\end{proof}

The shape of the parameter domain $\Omega$ is immaterial. For any nonempty open $\Omega\subset\C$, one can replace the concentric closed disks in the construction of $K_j$ by a compact exhaustion of $\Omega$ and apply Cauchy's estimate to obtain the same result.

\begin{defi}[Uniformly linearizable]
Let $\Omega$ be an open subset of $\C$. A family of maps
\begin{equation}\label{equ:f-a-z}
f_t(z)=e^{2\pi i\alpha} z+\sum_{n=2}^{\infty} a_n(t) z^n
\end{equation}
is \textit{uniformly linearizable} for $t\in\Omega$ if there exists $r>0$ and a family of conformal maps $H_t(\zeta)=\zeta+O(\zeta^2)$ such that $f_t(H_t(\zeta))=H_t(e^{2\pi i\alpha} \zeta)$ for all $t\in\Omega$ and $|\zeta|<r$.
\end{defi}

Uniform linearizability means that all $f_t$ for $t\in\Omega$ have Siegel disks whose ``size" (conformal radius or inner radius) is uniformly bounded below.
Uniform linearizability on a parameter disk implies that $E$ in \eqref{equ:E-polar} is nonpolar and we could apply Theorem \ref{thm:Perez-Marco-Geyer} provided the degrees of the coefficients $a_n(t)$ of $f_t$ can be controlled well.

\subsection{Proof of the main results assuming suitable perturbations}

We need to use the following result for the sine and tangent families.

\begin{lem}\label{lem:square}
Let \(f(z)=e^{2\pi i\alpha} z+O(z^3)\) with $\alpha\in\R\setminus\Q$ be an odd holomorphic germ.
Then \(f\) is locally linearizable at $0$ if and only if \(f(\sqrt{z})^2\) is.
\end{lem}

\begin{proof}
Let \(\widetilde{f}(z):=f(\sqrt{z})^2=e^{4\pi i\alpha} z+O(z^2)\). If $h(\zeta)=\zeta+O(\zeta^2)$ is the normalized linearizer of \(f\) satisfying $f(h(\zeta))=h(e^{2\pi i\alpha}\zeta)$, then \(-h(-\zeta)\) is another normalized linearizer. Hence \(h(-\zeta)=-h(\zeta)\) and $\widetilde{h}(\zeta):=h(\sqrt \zeta)^2$ is a holomorphic germ with \(\widetilde{h}'(0)=1\) satisfying \(\widetilde{f}(\widetilde{h}(\zeta))=\widetilde{h}(e^{4\pi i\alpha}\zeta)\).

Conversely, we write a normalized linearizer of \(\widetilde{f}(z)=f(\sqrt{z})^2\) as \(\widetilde{h}(\zeta)=\zeta u(\zeta)\), where \(u(0)=1\), and choose the square root of \(u\) with value one at \(0\). The germ
$h(\zeta):=\zeta\sqrt{u(\zeta^2)}$ has derivative one and satisfies \(f(h(\zeta))^2=h(e^{2\pi i\alpha} \zeta)^2\).
The two germs inside the squares have the same nonzero derivative at \(0\), so they agree.
\end{proof}

Recall that $\MB$ is the set of Brjuno numbers.
By \cite[Theorem 3]{Oku01} and \cite[Lemma 4.2]{BC11}, we have

\begin{lem}\label{lem:Brjuno-k}
Let $\alpha\in\R\setminus\Q$ and $m\in\N^+$. Then $\alpha\in\MB$ if and only if $m\alpha\in\MB$.
\end{lem}

In this paper, we only use the case $m=2$ when constructing semi-conjugacies. Now we state three theorems which imply Theorems \ref{thm:sin}, \ref{thm:tan} and \ref{thm:exp}.

\begin{thm1}\label{thm:unif-Siegel-sin}
If $\widetilde{S}(z)=e^{2\pi i\alpha} \sin^2\sqrt{z}$ with $\alpha\in\R\setminus\Q$ is locally linearizable at $0$, then the family of entire functions
\begin{equation}\label{equ:sin-parameter}
\widetilde{S}_t(z)=e^{2\pi i\alpha} \sin^2\sqrt{z}+t(1-\cos\sqrt{z})^2
\end{equation}
is uniformly linearizable for all \(t\) in a sufficiently small disk about \(0\).
\end{thm1}

\begin{thm1}\label{thm:unif-Siegel-tan}
If $\widetilde{T}(z)=e^{2\pi i\alpha} \tan^2\sqrt{z}$ with $\alpha\in\R\setminus\Q$ is locally linearizable at $0$, then the family of meromorphic functions
\begin{equation}\label{equ:tan-parameter}
\widetilde{T}_t(z)=e^{2\pi i\alpha}\frac{(1-\cos\sqrt{z})(2-t(1-\cos\sqrt{z}))}{(1-t(1-\cos\sqrt{z}))^2}
\end{equation}
is uniformly linearizable for all \(t\) in a small disk about \(1\), where \(\widetilde{T}_t(0)=0\), \(\widetilde{T}_t'(0)=e^{2\pi i\alpha}\) for every \(t\in\C\), and
\begin{equation}\label{t:eq:endpoints}
\widetilde{T}_1(z)=e^{2\pi i\alpha}\tan^2\sqrt z \text{\quad and\quad}
\widetilde{T}_0(z)=4e^{2\pi i\alpha}\sin^2\frac{\sqrt{z}}{2}.
\end{equation}
\end{thm1}

\begin{thm1}\label{thm:unif-Siegel-exp}
If $E_\alpha(z)=e^{2\pi i\alpha}(e^z-1)$ is locally linearizable at $0$, then there exist $p_0\in\C\setminus\{0,-2\}$ and $u_0\in\C\setminus\{0\}$ such that the family of meromorphic functions
\begin{equation}\label{equ:exp-parameter}
\widetilde{E}_t(z)=e^{2\pi i\alpha}(e^z-1)+(u_0+t)\Bigg(\frac{p_0+1}{p_0^2}(e^z-1)+\frac{e^z}{z-p_0}+\frac1{p_0}\Bigg)
\end{equation}
is uniformly linearizable for all \(t\) in a sufficiently small disk about \(0\).
\end{thm1}

\begin{proof}[Proof of Theorem \ref{thm:sin} assuming Theorem \ref{thm:unif-Siegel-sin}]
Suppose that $S_\alpha(z)=e^{2\pi i\alpha} \sin z$ with $\alpha\in\R\setminus\Q$ is locally linearizable at $0$. By Lemma \ref{lem:square}, $\widetilde{S}(z)=e^{4\pi i\alpha} \sin^2\sqrt{z}$ is locally linearizable at $0$. By Theorem \ref{thm:unif-Siegel-sin} (replacing $\alpha$ there by $2\alpha$) and Theorem \ref{thm:Perez-Marco-Geyer}(b), we have $2\alpha\in\MB$. Thus by Lemma \ref{lem:Brjuno-k}, we have $\alpha\in\MB$.
\end{proof}

\begin{proof}[Proof of Theorem \ref{thm:tan} assuming Theorems \ref{thm:unif-Siegel-sin} and \ref{thm:unif-Siegel-tan}]
Suppose that $T_\alpha(z)=e^{2\pi i\alpha} \tan z$ with $\alpha\in\R\setminus\Q$ is locally linearizable at $0$. By Lemma \ref{lem:square}, $\widetilde{T}(z)=e^{4\pi i\alpha} \tan^2\sqrt{z}$ is locally linearizable at $0$. By Theorem \ref{thm:unif-Siegel-tan} (replacing $\alpha$ there by $2\alpha$), we have
\begin{equation}
\begin{split}
\widetilde{T}_t(z)=&~e^{4\pi i\alpha}\sum_{n\geq 1}(n+1)t^{n-1}(1-\cos\sqrt{z})^n \\
=&~e^{4\pi i\alpha}\sum_{n\geq 1}2^n(n+1)t^{n-1}\sin^{2n}\frac{\sqrt{z}}{2}=e^{4\pi i\alpha}z+\sum_{n\geq 2}a_n(t)z^n,
\end{split}
\end{equation}
where $a_n$ is a polynomial of $t$. Since $\sin^{2n}\frac{\sqrt{z}}{2}={z^n}/{2^{2n}}+O(z^{n+1})$ near $0$ for all $n\geq 1$, we have $\deg a_n\leq n-1$ and $[t^{n-1}]a_n(t)=e^{4\pi i\alpha}(n+1)/2^n\neq 0$ for all $n\geq 2$.
By Theorem \ref{thm:Perez-Marco-Geyer}(a), we conclude that $z\mapsto 4e^{4\pi i\alpha}\sin^2\frac{\sqrt{z}}{2}$ is locally linearizable at $0$.
By Lemma \ref{lem:square}, it follows that $S_\alpha(z)=e^{2\pi i\alpha}\sin z$ is locally linearizable at $0$. Hence we have $\alpha\in\MB$ by Theorem \ref{thm:sin}.
\end{proof}

\begin{proof}[Proof of Theorem \ref{thm:exp} assuming Theorem \ref{thm:unif-Siegel-exp}]
Suppose that $E_\alpha(z)=e^{2\pi i\alpha} (e^z-1)$ with $\alpha\in\R\setminus\Q$ is locally linearizable at $0$. By Theorem \ref{thm:unif-Siegel-exp}, we write
\begin{equation}
\widetilde{E}_t(z)=e^{2\pi i\alpha}z+\sum_{n\geq 2}a_n(t)z^n.
\end{equation}
Hence $a_n$ is a polynomial in $t$ with $\deg a_n\leq 1$ for all $n\geq 2$ and $[t]a_2(t)=-\frac{p_0+2}{2p_0^3}\neq 0$.
By Theorem \ref{thm:Perez-Marco-Geyer}(b), we have $\alpha\in\MB$.
\end{proof}

\section{Linearization of the sine family}\label{sec:sin}

In this section, we perform a quasiconformal surgery on the semi-conjugacy of the sine family and prove Theorem \ref{thm:unif-Siegel-sin}.

\subsection{The surgery}

By direct calculations, we have the following result.

\begin{lem}\label{lem:basic-sin}
The entire function
\begin{equation}
S(z)=\lambda \sin^2\sqrt{z}
\end{equation}
with $\lambda\neq 0$ has no finite asymptotic values, and exactly two critical values $0$ and $\lambda$, where
\begin{equation}
\begin{split}
S^{-1}(0)=&~\{0\}\cup\{c_k=k^2\pi^2:k\geq 1\} \text{ and } \\
S^{-1}(\lambda)=&~\{c_k'=(k-\tfrac12)^2\pi^2:k\geq 1\},
\end{split}
\end{equation}
and each $c_k$ and $c_k'$ is a critical point of local degree two.
\end{lem}

In the rest of this section, we fix $\lambda=e^{2\pi i\alpha}$ with $\alpha\in\R\setminus\Q$ such that $S$ is locally linearizable at $0$.
Let $\Delta_0:=h(\D_{r_0})$ be a bounded invariant linearization domain of the Siegel disk of $S$, where $h(\zeta)=\zeta+O(\zeta^2)$ is the normalized linearizer.

\begin{lem}\label{lem:disk-preimages}
There exists a sufficiently small $r\in(0,1/2)$ such that $\overline{\D}_{2r}\subset\Delta_0$ and $S^{-1}(\D_{2r})=\bigcup_{k\geq 0} U_k$,
where $(U_k)_{k\geq 0}$ are pairwise disjoint bounded Jordan domains with smooth boundaries which contain $0$ and $(c_k)_{k\geq 1}$ respectively.
Moreover, \(S:U_0\to \D_{2r}\) is conformal and \(S:U_k\to \D_{2r}\) has degree two for all \(k\geq1\).
\end{lem}

\begin{proof}
For small \(2r>0\), the components of \(\{\zeta\in\C:|\sin \zeta|<\sqrt{2r}\}\) are small symmetric Jordan domains
\begin{equation}\label{equ:U_k-pri}
\{U_k':=U_0'+k\pi:k\in\Z\}
\end{equation}
with pairwise disjoint closures, where $0\in U_0'$. The proof is complete by setting $U_k:=\{\zeta^2:\zeta\in U_k'\}$, where $k\geq 0$.
\end{proof}

Note that $U_0\subset\Delta_0$ and $U_k\cap\Delta_0=\emptyset$ for all $k\geq1$.
Let \(\eta:\C\to[0,1]\) be a smooth function such that
\[
\eta=1\text{ on }\D_r \text{\quad and\quad}\supp(\eta)\Subset \D_{2r}.
\]
For a small complex parameter \(\beta\), put
\begin{equation}\label{c:eq:chi}
\chi_\beta(w):=w+\beta\eta(w).
\end{equation}
If \(|\beta|\cdot\|\nabla\eta\|_\infty<1\), then $\chi_\beta:\C\to\C$ is a quasiconformal mapping. Indeed, $\chi_\beta(w)-w$ has Lipschitz constant less than one. Hence $\chi_\beta$ is injective, proper and onto. It agrees with the identity near and outside \(\T_{2r}\), and therefore maps \(\D_{2r}\) onto itself. Its complex dilatation satisfies
\begin{equation}\label{c:eq:chidilatation}
\mu_{\chi_\beta}(w)
=\frac{\beta\,\eta_{\bar w}(w)}
       {1+\beta\,\eta_w(w)}\text{\quad and\quad} \|\mu_{\chi_\beta}\|_\infty\leq M|\beta|<1/2
\end{equation}
for a constant \(M\) on a sufficiently small parameter disk. For \(|\beta|<r\), we have
\begin{equation}\label{c:eq:chifibers}
\chi_\beta(0)=\beta \text{\quad and\quad}
\chi_\beta^{-1}(0)=-\beta.
\end{equation}

Let \(\boldsymbol t=(t_k)_{k\geq1}\) be any bounded sequence of sufficiently small norm. Then the map \(F_{\boldsymbol t}:\C\to\C\)  defined by
\begin{equation}\label{c:eq:independent}
F_{\boldsymbol t}(z):=
\begin{cases}
\chi_{t_k}(S(z)),&z\in U_k \text{ with } k\geq1\\
S(z),&z\notin\bigcup_{k\geq1}U_k
\end{cases}
\end{equation}
is a quasiregular map satisfying
\begin{equation}\label{c:eq:Pproperties}
\quad F_{\boldsymbol t}(U_k)=\D_{2r}\subset\Delta_0  \text{\quad and\quad}   |F_{\boldsymbol t}(z)-S(z)|\leq\|\boldsymbol t\|_\infty.
\end{equation}

\begin{lem}\label{c:lem:straightening}
For sufficiently small \(\|\boldsymbol t\|_\infty\), there exists a quasiconformal homeomorphism \(\Phi_{\boldsymbol t}:\EC\to\EC\), which is conformal in \(\Delta_0\), satisfying $\Phi_{\boldsymbol t}(0)=0$, $\Phi_{\boldsymbol t}'(0)=1$, $\Phi_{\boldsymbol t}(\infty)=\infty$, such that
\[
G_{\boldsymbol t}
 =\Phi_{\boldsymbol t}\circ F_{\boldsymbol t}
       \circ\Phi_{\boldsymbol t}^{-1}:\C\to\C
\]
is an entire function, and the maximal dilatation of \(\Phi_{\boldsymbol t}\) tends to one as \(\|\boldsymbol t\|_\infty\to0\).
The function $G_{\boldsymbol t}$ has multiplier $\lambda$ at $0$ and normalized univalent linearizers on one fixed disk.

Moreover, for any fixed bounded sequence \((\varepsilon_k)_{k\geq 1}\), the one-parameter choice \(\bt=(t_k=t\varepsilon_k)_{k\geq 1}\) gives maps \(\Phi_t(z)\) holomorphic in $t$ for each fixed finite $z$, and jointly holomorphic in \((t,z)\) on the product of the parameter disk with \(\Delta_0\).
\end{lem}

\begin{proof}
The proof is based on performing a standard quasiconformal surgery. Let $\mu_{\boldsymbol t}:=0$ in $\Delta_0$ be the zero Beltrami differential. Since $F_{\boldsymbol t}|_{\Delta_0}=S|_{\Delta_0}$ is conformal in $\Delta_0$, we have $F_{\boldsymbol t}^*\mu_{\boldsymbol t}=\mu_{\boldsymbol t}$ on $\Delta_0$. Spread $\mu_{\boldsymbol t}$ along the backward orbit of $\Delta_0$ by using the iterates of $F_{\boldsymbol t}$, i.e., define
\begin{equation}
\mu_{\boldsymbol t}:=(F_{\boldsymbol t}^{\circ n})^*(\mu_{\boldsymbol t}) \text{\quad on } F_{\boldsymbol t}^{-n}(\Delta_0).
\end{equation}
In the rest of $\EC$, set $\mu_{\boldsymbol t}:=0$. From the definition, it is clear that $\mu_{\bt}$ is $F_{\bt}$-invariant. Note that $\mu_{\bt}$ has bounded dilatation since the orbit of each point in $\C$ passes the possible non-holomorphic (but quasiregular) place $\bigcup_{k\geq1}\{z\in U_k:r\leq |S(z)|<2r\}$ of $F_{\bt}$ at most once. In particular, for sufficiently small \(\|\boldsymbol t\|_\infty\), by \eqref{c:eq:chidilatation} we have $\|\mu_{\boldsymbol t}\|_\infty\leq M\|\boldsymbol t\|_\infty<1/2$.
The existence of the desired quasiconformal mapping \(\Phi_{\boldsymbol t}:\EC\to\EC\) follows by the measurable Riemann mapping theorem.
Moreover, the maximal dilatation satisfies
\[\label{equ:K-t-sin}
K(\Phi_{\boldsymbol t})
 \leq\frac{1+M\|\boldsymbol t\|_\infty}
           {1-M\|\boldsymbol t\|_\infty}\to 1 \text{\quad as } \|\boldsymbol t\|_\infty\to0.
\]

For the normalized linearizer \(h:\D_{r_0}\to\Delta_0\) with $h(\zeta)=\zeta+O(\zeta^2)$  of \(S\), we have
\begin{equation}
G_{\boldsymbol t}(h_{\boldsymbol t}(\zeta))=h_{\boldsymbol t}(\lambda \zeta) \text{ for }\zeta\in\D_{r_0}, \text{\quad where }h_{\boldsymbol t}=\Phi_{\boldsymbol t}\circ h
\end{equation}
is univalent on \(\D_{r_0}\) and has derivative one at \(0\). This proves the uniform linearization and the multiplier assertion. Finally, the choice \((t_k=t\varepsilon_k)_{k\geq 1}\) produces a Beltrami differential $\mu_t:=\mu_{\bt}$ which is holomorphic in $t$ as an $L^\infty$-valued function on a smaller parameter disk. The holomorphic dependence of $\Phi_t$ follows from the Ahlfors-Bers theorem \cite{AB60}.
\end{proof}

\subsection{The special sequence and rigidity}

For \(\boldsymbol t=(t_k)_{k\geq1}\), we now use the following one-parameter specialization
\begin{equation}\label{s:eq:alternating}
t_{2j}=0 \text{\quad and\quad}
t_{2j-1}=t\quad(j\geq1),
\end{equation}
and write the objects $F_t,\Phi_t,G_t, h_t$ and $\mu_t$ in Lemma \ref{c:lem:straightening} corresponding to $\boldsymbol t$, where $|t|$ is small enough. Denote
\begin{equation}\label{s:eq:vw}
v_t:=\Phi_t(t) \text{\quad and\quad} w_t:=\Phi_t(\lambda).
\end{equation}
They are holomorphic near \(t=0\). Since \(\Phi_0=\mathrm{id}\), \(\Phi_t(0)=0\) and \(\Phi_t'(0)=1\), we have
\begin{equation}\label{s:eq:vwexp}
v_t=t+O(t^2) \text{\quad and\quad} w_0=\lambda.
\end{equation}
By Lemma \ref{lem:basic-sin} and \eqref{c:eq:chifibers}, the critical values of \(G_t\) are \(0,v_t\) and $w_t$, with the assignments
\[
G_t(\Phi_t(c_{2j}))=0,\quad
G_t(\Phi_t(c_{2j-1}))=v_t \text{\quad and\quad}
G_t(\Phi_t(c_k'))=w_t.
\]

To put the first displaced critical point $\Phi_t(c_1)=\Phi_t(\pi^2)$ back to $\pi^2$, we set
\begin{equation}\label{eq:scale}
 \delta_t:=\frac{\pi^2}{\Phi_t(\pi^2)} \text{\quad and\quad}
 \widetilde{G}_t(z):=\delta_tG_t(z/\delta_t).
\end{equation}
Then $\delta_t$ is holomorphic, $\delta_0=1$, and
\begin{equation}\label{eq:marks}
 \widetilde{G}_t(0)=0,\qquad \widetilde{G}_t'(0)=\lambda \text{\quad and\quad} \widetilde{G}_t(\pi^2)=\delta_t v_t.
\end{equation}
By the continuity of $\delta_t$, shrinking the parameter disk if necessary, we assume that $|\delta_t|>1/2$. Hence the normalized linearizers
\begin{equation}\label{equ:h-t-tilde}
\widetilde h_t(\zeta):=\delta_t h_t(\zeta/\delta_t)
\end{equation}
are univalent in the common disk $\mathbb D_{r_0/2}$.

Let $L(\zeta):=\zeta^2$ and let $\mathcal{G}$ be the group generated by
\begin{equation}\label{equ:sigma-1-2}
\sigma_0(\zeta):=-\zeta \text{\quad and\quad}\sigma_1(\zeta):=2\pi-\zeta.
\end{equation}
Its elements are $\zeta\mapsto\pm\zeta+2k\pi$, where $k\in\Z$. The generators act on the domains $U'_k$ of \eqref{equ:U_k-pri} by $k\mapsto-k$ and $k\mapsto2-k$. Both of them preserve parity. By the surgery construction \eqref{c:eq:independent} and the choice \eqref{s:eq:alternating}, we have
\begin{equation}
F_t\circ L(\zeta)=
\begin{cases}
\chi_t(\lambda\sin^2\zeta),&\zeta\in U_k' \text{ for odd } k,\\
\lambda\sin^2\zeta,& \text{otherwise}.
\end{cases}
\end{equation}
Then $F_t\circ L$ is invariant under the generators $\sigma_0$ and $\sigma_1$. Therefore,
\begin{equation}\label{eq:sym}
 F_t\circ L\circ\gamma=F_t\circ L, \text{\quad for all }\gamma\in\mathcal{G}.
\end{equation}

\begin{prop}\label{prop:cos}
Suppose that for every $\xi\in\C$ with $|\xi|>2$, the set $\{\zeta\in\C: F_t\circ L(\zeta)=\xi\}$ form exactly two $\mathcal{G}$-orbits. Then there exists a quadratic polynomial $Q_t$ such that
\begin{equation}\label{eq:quotient}
 \widetilde{G}_t(z)=Q_t(\cos\sqrt z),
\end{equation}
where
\begin{equation}\label{equ:Q-t-1}
Q_t(1)=0,\quad Q_t'(1)=-2\lambda \text{\quad and\quad} Q_t(-1)=\delta_t v_t.
\end{equation}
\end{prop}

\begin{proof}
\emph{Step 1. Straightening in the $\zeta$-plane.}
Since $F_t^*\mu_t=\mu_t$, where $\mu_t$ is the Beltrami coefficient introduced in the proof of Lemma \ref{c:lem:straightening}, we have
\[
 \widehat\mu_t:=L^*\mu_t=L^*(F_t^*\mu_t)=(F_t\circ L)^*\mu_t.
\]
Hence by \eqref{eq:sym}, for each $\gamma\in\mathcal{G}$,
\[
 \gamma^*\widehat\mu_t=(F_t\circ L\circ\gamma)^*\mu_t
       =(F_t\circ L)^*\mu_t=\widehat\mu_t.
\]
Let $\Psi_t:\EC\to\EC$ be the quasiconformal mapping solving the Beltrami equation for $\widehat\mu_t$ which fixes $0,\pi,\infty$.  For $j=0,1$ the maps $\Psi_t\circ\sigma_j$ and $\Psi_t$ have the same Beltrami coefficient, so $\Psi_t\circ\sigma_j\circ\Psi_t^{-1}$ is conformal.
It fixes $\infty$ and $\Psi_t(j\pi)=j\pi$. It is therefore of the form $\zeta\mapsto j\pi+A(\zeta-j\pi)$ for some $A\neq 0$. Since it is a nonidentity involution, we have $A^2=1$ and $A\ne1$. Thus it equals $\sigma_j$. Therefore, $\Psi_t\circ\sigma_j=\sigma_j\circ\Psi_t$ and $\Psi_t$ commutes with $\mathcal{G}$.

\smallskip
\emph{Step 2. The normalization of the square map.}
The Beltrami coefficient of $\Phi_t\circ L$ is $L^*\mu_t=\widehat\mu_t$ and hence is the same as $\Psi_t$. It follows that $\Phi_t\circ L\circ\Psi_t^{-1}:\C\to\C$ is holomorphic and therefore is a quadratic polynomial since $L$ has degree two. Note that $L$ has exactly one critical point at $0$. We conclude that $\Phi_t\circ L\circ\Psi_t^{-1}$ is a constant times $\zeta^2$. Evaluating at $\zeta=\pi$, since
$\Psi_t^{-1}(\pi)=\pi$, we have
\[
 \Phi_t\circ L\circ\Psi_t^{-1}(\zeta)
   =\frac{\Phi_t(\pi^2)}{\pi^2}\zeta^2=\frac{\zeta^2}{\delta_t}.
\]
Equivalently, $\Phi_t^{-1}(\zeta^2/\delta_t)=L(\Psi_t^{-1}(\zeta))$. Substituting this into $\widetilde{G}_t(\zeta^2)=\delta_tG_t(\zeta^2/\delta_t)$ yields
\begin{equation}\label{eq:lift}
 \widetilde{G}_t(\zeta^2)=\delta_t\Phi_t\bigl(F_t(L(\Psi_t^{-1}(\zeta)))\bigr).
\end{equation}
Replacing $\zeta$ by $\gamma(\zeta)$ on the right leaves it unchanged: $\Psi_t^{-1}$ commutes with $\gamma$ by Step~1, and $F_t\circ L$ is
$\mathcal{G}$-invariant by~\eqref{eq:sym}. Thus $\zeta\mapsto\widetilde{G}_t(\zeta^2)$ is even and $2\pi$-periodic.

\smallskip
\emph{Step 3. Descent through cosine.}
Note that
\[
 \cos\zeta_1=\cos\zeta_2
 \quad\Longleftrightarrow\quad
 \zeta_2=\pm\zeta_1+2k\pi\quad\text{for some }k\in\Z.
\]
For $\omega\in\C$, choose any $\zeta$ with $\cos\zeta=\omega$. By Step 2, any of these choices gives the same value of $\widetilde{G}_t(\zeta^2)$. Hence
\begin{equation}\label{equ:Q-t}
\omega\mapsto Q_t(\omega)=Q_t(\cos\zeta):=\widetilde{G}_t(\zeta^2)
\end{equation}
is well-defined and we have \eqref{eq:quotient}.
Note that $Q_t:\C\to\C$ is continuous in $\C$ and holomorphic in $\C\setminus\{1,-1\}$. Hence $Q_t$ is an entire function.

\smallskip
\emph{Step 4. Counting the fibers.}
Replacing $\zeta$ by $\Psi_t(\zeta)$ in~\eqref{eq:lift} and using Step 3, we have
\[\label{equ:use-1}
 Q_t\bigl(\cos(\Psi_t(\zeta))\bigr)=\delta_t\Phi_t(F_t\circ L(\zeta)).
\]
For fixed $\xi\in\C$, consider the induced map
\[
 \begin{aligned}
 \{\zeta\in\C:F_t\circ L(\zeta)=\xi\}/\mathcal{G}
 &\to\{\omega\in\C:Q_t(\omega)=\delta_t\Phi_t(\xi)\},\\
 \mathcal{G}\zeta&\mapsto\cos(\Psi_t(\zeta)).
 \end{aligned}
\]
We claim that it is well defined and bijective. Indeed, $\cos(\Psi_t(\zeta_1))=\cos(\Psi_t(\zeta_2))$ holds precisely when $\Psi_t(\zeta_2)=\gamma(\Psi_t(\zeta_1))$ for some $\gamma\in\mathcal{G}$, which by Step 1 is equivalent to $\zeta_2=\gamma(\zeta_1)$, which proves the injectivity.
To prove surjectivity, choose any $\omega\in\C$ in the target such that $Q_t(\omega)=\delta_t\Phi_t(\xi)$.
If we write $\omega=\cos(\Psi_t(\zeta))$ for some $\zeta$, then by \eqref{equ:use-1} we have $\delta_t\Phi_t(F_t\circ L(\zeta))=\delta_t\Phi_t(\xi)$. Hence $F_t\circ L(\zeta)=\xi$ by the injectivity of $\Phi_t$ and $\delta_t\ne0$, which proves the surjectivity.

By the assumption, for every $|\xi|>2$, the set $\{\zeta\in\C:F_t\circ L(\zeta)=\xi\}/\mathcal{G}$ has exactly two elements. Thus $\{\omega\in\C:Q_t(\omega)=\delta_t\Phi_t(\xi)\}$ has exactly two elements. This implies that each value in $\{\delta_t\Phi_t(\xi):|\xi|>2\}$ has exactly two distinct preimages of $Q_t$ in $\C$. Therefore, $Q_t$ is a quadratic polynomial by Picard's great theorem.

Finally, by \eqref{eq:marks} and \eqref{eq:quotient}, from $\cos\sqrt{0}=1$ and $\cos\sqrt{\pi^2}=-1$ we have $Q_t(1)=0$ and $Q_t(-1)=\delta_t v_t$.
From $\widetilde{G}_t'(z)=-\frac{\sin\sqrt{z}}{2\sqrt{z}}Q_t'(\cos\sqrt{z})$, we obtain $Q_t'(1)=-2\lambda$.
\end{proof}

\subsection{Proof of Theorem \ref{thm:unif-Siegel-sin}}

By \eqref{c:eq:independent} and \eqref{c:eq:Pproperties}, for any $|\xi|>2$, the modified map $F_t$ does not take the value
$\xi$ in any surgery component $U_k$, where $k\geq 1$. Hence
\[\label{equ:F-t-zeta}
 F_t(\zeta^2)=\xi\quad\Longleftrightarrow\quad \lambda\sin^2\zeta=\xi \quad\Longleftrightarrow\quad
 \cos^2\zeta=1-\xi/\lambda.
\]
The two distinct values of $\cos\zeta$ give two $\mathcal{G}$-orbits. By Proposition \ref{prop:cos}, $Q_t$ is a quadratic polynomial. The conditions in \eqref{equ:Q-t-1} imply
\[
 Q_t(\omega)=\lambda(1-\omega^2)+\frac{\delta_t v_t}{4}(1-\omega)^2.
\]
By \eqref{eq:quotient} we obtain
\begin{equation}
\widetilde{G}_t(z)=Q_t(\cos\sqrt z)=\lambda\sin^2\sqrt{z}+\frac{\delta_t v_t}{4}(1-\cos\sqrt{z})^2.
\end{equation}
Note that $\delta_t$ is holomorphic and $\delta_0=1$. By \eqref{s:eq:vwexp}, we have $\frac{\delta_t v_t}{4}=\frac{t}{4}+O(t^2)$ in a small neighborhood of $0$.
By \eqref{eq:marks} and \eqref{equ:h-t-tilde}, $\widetilde{G}_t$ is uniformly linearizable when $t$ lies in a small neighborhood of $0$. Then Theorem \ref{thm:unif-Siegel-sin} is proved by a locally biholomorphic parameter change.
\hfill$\square$

\section{Linearization of the tangent family}\label{sec:tan}

In this section, we perform a similar quasiconformal surgery on the semi-conjugacy of the tangent family and prove Theorem \ref{thm:unif-Siegel-tan}.

\subsection{The omitted value and the surgery rigidity}

By direct calculations, we have the following result.

\begin{lem}\label{lem:basic-tan}
For $\lambda\neq 0$, the meromorphic function
\[
 T(z)=\lambda\tan^2\sqrt z=\lambda\left(\frac1{\cos^2\sqrt z}-1\right):\C\to\EC
\]
omits the asymptotic value $-\lambda$ and has exactly two critical values $0$ and $\infty$, where
\begin{equation}
\begin{split}
T^{-1}(0)=&~\{0\}\cup\{c_k=k^2\pi^2:k\geq 1\} \text{ and } \\
T^{-1}(\infty)=&~\{c_k'=(k-\tfrac12)^2\pi^2:k\geq 1\},
\end{split}
\end{equation}
and each $c_k$ and $c_k'$ is a critical point of local degree two.
\end{lem}

Denote $\lambda=e^{2\pi i\alpha}$ with $\alpha\in\R\setminus\Q$. Throughout the rest of this section, we assume that $T$ is locally linearizable at $0$.
As in Section \ref{sec:sin}, we choose $\Delta_0:=h(\D_{r_0})$ and $0<r<1/2$ with $\overline{\D}_{2r}\subset\Delta_0$, where $h(\zeta)=\zeta+O(\zeta^2)$ is the normalized linearizer.
By a similar argument, we conclude that Lemma \ref{lem:disk-preimages} holds with $T$ in place of $S$.
Hence $T^{-1}(\D_{2r})=\bigcup_{k\geq 0}U_k$, where $(U_k)_{k\geq 0}$ are pairwise disjoint bounded Jordan domains with smooth boundaries which contain $0$ and $(c_k)_{k\geq 1}$ respectively.

Applying \eqref{c:eq:independent} with $T$ in place of $S$ and \eqref{s:eq:alternating} with the same sequence $\bt=(t_k)_{k\geq1}$, we obtain a similarly defined quasiregular map $F_t:\C\to\EC$. Similar to the proof of Lemma \ref{c:lem:straightening}, we obtain normalized quasiconformal mappings $\Phi_t:\EC\to\EC$ and transcendental meromorphic maps
\begin{equation}
G_t=\Phi_t\circ F_t\circ\Phi_t^{-1}:\C\to\EC
\end{equation}
with only double poles.
Denote
\begin{equation}\label{equ:v-t-w-t}
v_t:=\Phi_t(t) \text{\quad and\quad} w_t:=\Phi_t(-\lambda).
\end{equation}
Since the modified components $(U_k)_{k\geq 1}$ are mapped into $\D_{2r}$, the map $F_t$ still omits $-\lambda$. Thus $G_t$ omits $w_t$.
We define $\delta_t$ and $\widetilde{G}_t$ as in \eqref{eq:scale}.
We still have \eqref{eq:marks} and \eqref{equ:h-t-tilde} and $\widetilde{G}_t$ is uniformly linearizable when $t$ lies in a small neighborhood of $0$.

Let $\mathcal{G}$ be the group generated by $\sigma_0$ and $\sigma_1$ in \eqref{equ:sigma-1-2}. Then we still have the invariance $F_t\circ L\circ\gamma=F_t\circ L$ for all $\gamma\in\mathcal{G}$ as in \eqref{eq:sym}, where $L(\zeta)=\zeta^2$.

\begin{prop}\label{prop:cos-tangent}
For the quasiregular map $F_t:\C\to\EC$ constructed above from $T$, suppose for every $\xi\in\C$ with $|\xi|>2$, the solutions of $\{\zeta\in\C: F_t\circ L(\zeta)=\xi\}$ form exactly two $\mathcal{G}$-orbits. Then there exists a quadratic rational map $Q_t$ such that $\widetilde{G}_t(z)=Q_t(\cos\sqrt z)$ and \eqref{equ:Q-t-1} holds.
\end{prop}

\begin{proof}
The proof is analogous to that of Proposition \ref{prop:cos}.
The first two steps are the same. From Step 3 there, we see that $Q_t:\C\to\EC$ defined in \eqref{equ:Q-t} is continuous in $\C$ and meromorphic in $\C\setminus\{1,-1\}$. In particular, $Q_t$ is a meromorphic function in $\C$.
Similar to Step 4 in Proposition \ref{prop:cos}, infinity cannot be an essential singularity of $Q_t$ by Picard's great theorem.
Thus $Q_t$ is a quadratic rational map.
\end{proof}

\subsection{Proof of Theorem \ref{thm:unif-Siegel-tan}}

Similar to \eqref{equ:F-t-zeta}, for $|\xi|>2$ we have
\[\label{equ:cos-zeta}
 F_t(\zeta^2)=\xi\quad\Longleftrightarrow\quad \lambda\tan^2\zeta=\xi \quad\Longleftrightarrow\quad
 \cos^2\zeta=\frac{\lambda}{\xi+\lambda}.
\]
The two distinct values of $\cos\zeta$ in \eqref{equ:cos-zeta} give two $\mathcal{G}$-orbits. By Proposition \ref{prop:cos-tangent}, $Q_t$ is a quadratic rational map satisfying
\begin{equation}\label{equ:Q-t-2}
Q_t(1)=0,\quad Q_t'(1)=-2\lambda \text{\quad and\quad} Q_t(-1)=\delta_t v_t
\end{equation}
as in \eqref{equ:Q-t-1}.
Since $G_t$ omits $w_t$, we conclude that $\widetilde{G}_t$ omits $\delta_t w_t$ and $Q_t:\C\to\EC$ also omits $\delta_t w_t\in\C$
since cosine is onto $\C$. Its only preimage of this value on $\EC$ is therefore $\infty$ with local degree two. Therefore,
\begin{equation}
\widetilde{Q}_t:=1/(Q_t-\delta_t w_t)
\end{equation}
is a quadratic polynomial.

The zeros of $\widetilde{Q}_t$ are the poles of $Q_t$. By \eqref{equ:Q-t-2}, neither $1$ nor $-1$ is a pole of $Q_t$. Hence cosine is locally univalent over every pole of $Q_t$.
Since $\widetilde{G}_t$ has local degree two at each pole, all poles of
\begin{equation}
Q_t(\omega)=Q_t(\cos\zeta)=\widetilde{G}_t(\zeta^2)
\end{equation}
are double (see \eqref{equ:Q-t}). It follows that the polynomial $\widetilde{Q}_t$ has a double zero. Since $Q_t(1)=0$, we have
\begin{equation}\label{eq:tanR}
 Q_t(\omega)=\delta_t w_t\left(1-\frac{1}{(1-b_t(1-\omega))^2}\right)
 \quad\text{for some }b_t\ne0.
\end{equation}
By $Q_t'(1)=-2\lambda$, we get $b_t=-\lambda/(\delta_t w_t)$.
In particular, $b_t$ is holomorphic and $b_0=1$ since $\delta_0=1$ and $w_0=-\lambda$.
Substituting $\omega=\cos\sqrt z$ into~\eqref{eq:tanR}, we have
\begin{equation}
\widetilde{G}_t(z)=Q_t(\cos\sqrt{z})=\lambda\frac{(1-\cos\sqrt{z})(2-b_t(1-\cos\sqrt{z}))}{(1-b_t(1-\cos\sqrt{z}))^2}=\widetilde{T}_{b_t}(z).
\end{equation}

Since $Q_t(-1)=\delta_t v_t$ by \eqref{equ:Q-t-2}, we have
\[
 \delta_t v_t=4\lambda\frac{1-b_t}{(1-2b_t)^2}.
\]
Since $v_t=t+O(t^2)$ (see \eqref{s:eq:vwexp}) and $\delta_0=1$, a direct calculation shows that the derivative of $b_t$ at $t=0$ is $-1/(4\lambda)\ne0$.
Note that $\widetilde{G}_t$ is uniformly linearizable when $t$ lies in a small neighborhood of $0$. Hence $\widetilde{T}_t$ is uniformly linearizable when $t$ lies in a small neighborhood of $1$. This proves Theorem \ref{thm:unif-Siegel-tan}.
\hfill$\square$

\section{Linearization of the exponential family}\label{sec:exp}

In this section, we perform two quasiconformal surgeries on the exponential family and prove Theorem \ref{thm:unif-Siegel-exp}.

\subsection{From entire to meromorphic}\label{sec:insert}

Assume that
\begin{equation}
E(z)=\lambda(e^z-1)
\end{equation}
is locally linearizable at $0$, where $\lambda=e^{2\pi i\alpha}$ with $\alpha\in\R\setminus\Q$.
The semiconjugacies of sine and tangent families have critical orbits in the Fatou sets. However, the exponential family has no critical points. We shall use quasiconformal surgery to insert critical orbits and move their positions to produce a uniformly linearizable meromorphic family.

Let $\Delta_0$ be a bounded invariant linearization domain of $E$ about $0$. Since $E(2\pi\ii)=E(0)=0$ and $E$ is injective on $\Delta_0$, we can choose a small $0<r<1/2$ such that
$\overline{\D}_{3r}\subset\Delta_0$, and the inverse branch
\[
 \psi(w):=2\pi i+\log(1+w/\lambda) \text{\quad with } \psi(0)=2\pi i,
\]
maps $\D_{2r}$ onto a bounded domain $U$ disjoint from $\Delta_0$.
As in Section \ref{sec:sin}, let \(\eta:\C\to[0,1]\) be a smooth function such that
\[
\eta=1\text{ on }\D_r \text{\quad and\quad}\supp(\eta)\Subset \D_{2r}.
\]
For small $\beta\neq 0$, we define
\begin{equation}\label{eq:insert}
 g(w):=w+\eta(w)\left(-2\beta+\frac{\beta^2}{w}\right), \text{\quad where } g(0)=\infty.
\end{equation}

\begin{lem}\label{lem:insert}
For all sufficiently small $|\beta|>0$, $g:\C\to\EC$ is quasiregular with one simple pole and exactly two simple critical points $\beta$ and $-\beta$ whose corresponding critical values are $0$ and $-4\beta$. Moreover,
\[
 g(\overline{\D}_{2r}\setminus\D_r)\subset\D_{3r} \text{\quad and\quad}
 \|\mu_g\|_\infty\to 0 \text{ as }\beta\to 0.
\]
\end{lem}

\begin{proof}
For $w\in\D_r\setminus\{0\}$ we have
\[
 g(w)=\frac{(w-\beta)^2}{w} \text{\quad and\quad}
 g'(w)=1-\frac{\beta^2}{w^2}.
\]
Thus $0$ is a simple pole and $g$ has two simple critical points $\beta$ and $-\beta$ when $0<|\beta|<r$. Outside $\D_{2r}$ the map is the identity.
By direct calculations, in $\D_{2r}\setminus\D_r$ we have
\[
 g_w-1=\eta_w\cdot\left(-2\beta+\frac{\beta^2}{w}\right)
             -\eta\frac{\beta^2}{w^2} \text{\quad and\quad}
 g_{\bar w}=\eta_{\bar w}\cdot\left(-2\beta+\frac{\beta^2}{w}\right).
\]
Since $|w|\ge r$ and $\eta$ is fixed, $g_w-1$ and $ g_{\bar w}$ tend uniformly to zero as $\beta\to 0$. Take $|\beta|>0$ small enough such that $|g_w-1|+|g_{\bar w}|<1/8$.
Then $|g_w|>7/8$ and the Jacobian $|g_w|^2-|g_{\bar w}|^2>0$. Hence $g$ has no critical points in $\D_{2r}\setminus\D_r$. Moreover, $|g_{\bar w}/g_w|<1/7$ and $\|\mu_g\|_\infty\to 0$ as $\beta\to 0$. Finally, on the annulus $\overline{\D}_{2r}\setminus\D_r$, we have $|g(w)|\le 2r+2|\beta|+|\beta|^2/r<3r$ if $|\beta|<r/4$.
\end{proof}

By Lemma \ref{lem:insert}, the map \(F:\C\to\EC\)  defined by
\begin{equation}\label{eq:insert-g-E}
 F(z):=\begin{cases}
 g(E(z)),&z\in U,\\
 E(z),&z\notin U
 \end{cases}
\end{equation}
is a quasiregular map.
Note that $F$ is meromorphic in $\C$ except possibly in the annulus $E^{-1}(\overline{\D}_{2r}\setminus\D_r)\cap U$ and every orbit of $F$ passes through $E^{-1}(\overline{\D}_{2r}\setminus\D_r)\cap U$ at most once. Based on Lemma \ref{lem:insert}, by an argument analogous to the proof of Lemma \ref{c:lem:straightening}, we have the following result.

\begin{lem}\label{lem:straightening-exp}
For all sufficiently small \(|\beta|>0\), there exists a quasiconformal homeomorphism \(\Phi:\EC\to\EC\), which is conformal in \(\Delta_0\), satisfying $\Phi(0)=0$, $\Phi'(0)=1$, $\Phi(\infty)=\infty$, such that
\[
G
 =\Phi\circ F
       \circ\Phi^{-1}:\C\to\EC
\]
is a meromorphic function and the maximal dilatation of $\Phi$ satisfies \(K(\Phi)<4/3\) and $K(\Phi)\to 1$ as \(\beta\to0\).

The function $G$ has a linearizable domain centered at $0$ with multiplier $\lambda$, a simple pole and two simple critical points
$c_1=\Phi(\psi(\beta))$, $c_2=\Phi(\psi(-\beta))$, with distinct critical values
$v_1=0$ and $v_2=\Phi(-4\beta)\in\Phi(\Delta_0)$.
\end{lem}

In the following we fix the choice of the small $\beta\neq 0$ such that $K(\Phi)<4/3$.
The zeros $\{2k\pi i:k\in\Z\setminus\{1\}\}$ of $F$ give infinitely many zeros of $G$ under $\Phi$.
A \emph{prepole} is a finite point whose orbit reaches $\infty$ in finitely many steps. The map $G$ has infinitely many prepoles.
Indeed, the equation $E(z)=2\pi i$ has infinitely many solutions which are outside $U$ and $F(2\pi i)=\infty$. Their images under $\Phi$ are prepoles of $G$.

\subsection{The second surgery and the parameter map}\label{sec:rank}

Let $\Delta$ be the  Siegel disk of $G$ at $0$, and let
\begin{equation}
h:\D_{r_0}\to\Delta, \text{\quad where } h(\zeta)=\zeta+O(\zeta^2)
\end{equation}
be its normalized linearizer.
Thus $r_0$ is the \textit{conformal radius} of $\Delta$ at $0$ and $0<r_0<\infty$.
We choose two disks
\begin{equation}
D_1:=\D(v_1,2r_1) \text{\quad and\quad} D_2:=\D(v_2,2r_2)
\end{equation}
with disjoint closures such that $\overline{D}_1\cup\overline{D}_2\subset\Delta$. Decreasing their radii if necessary we obtain disjoint bounded neighborhoods $U_j$ of $c_j$ on which $G:U_j\to D_j$ is proper of degree two, where $j=1,2$.
Each $c_j$ lies in the Fatou set since its image belongs to $\Delta$, but not in $\Delta$ since $G|_\Delta$ is conformal. Moreover, the $\overline{U}_j$ can be chosen disjoint from $\Delta$ and from the pole of $G$.

For $j=1,2$, let \(\eta_j:\C\to[0,1]\) be a smooth function such that
\[
\eta_j=1\text{ on }\D(v_j,r_j) \text{\quad and\quad}\supp(\eta_j)\Subset \D(v_j,2r_j).
\]
For $(s,t)$ in a small bidisk about $(0,0)$, we define
\begin{equation}\label{eq:two}
 G_{s,t}(z):=\begin{cases}
 G(z)+s\eta_1(G(z)),&z\in U_1,\\
 G(z)+t\eta_2(G(z)),&z\in U_2,\\
 G(z),&\text{otherwise}.
 \end{cases}
\end{equation}
Both $G$ and $G_{s,t}$ map $U_j$ onto $D_j$ and agree on $\Delta$.

\begin{lem}\label{c:lem:straightening-G-s-t}
For $(s,t)$ in a small bidisk about $(0,0)$, there exists a quasiconformal homeomorphism \(\Phi_{s,t}:\EC\to\EC\), which is conformal in \(\Delta\), satisfying $\Phi_{s,t}(0)=0$, $\Phi_{s,t}'(0)=1$, $\Phi_{s,t}(\infty)=\infty$, such that
\[
 \widetilde{G}_{s,t}=\Phi_{s,t}\circ G_{s,t}\circ\Phi_{s,t}^{-1}:\C\to\EC
\]
is a transcendental meromorphic function, and the maximal dilatation $K(\Phi_{s,t})$ of \(\Phi_{s,t}\) satisfies \(K(\Phi_{s,t})<4/3\) and $K(\Phi_{s,t})\to 1$ as \(\max\{|s|,|t|\}\to0\).
The Siegel disk of $\widetilde{G}_{s,t}$ centered at $0$ is $\Phi_{s,t}(\Delta)$ with multiplier $\lambda$ and its conformal radius at $0$ is $r_0$.

The maps \(\Phi_{s,t}(z)\) depend holomorphic in \(s,t\) for each fixed finite \(z\), and jointly holomorphic in \((s,t,z)\) on the product of the parameter bidisk with \(\Delta\).
\end{lem}

\begin{proof}
Note that $G_{s,t}$ is meromorphic in $\C$ except in $\overline{U}_1\cup \overline{U}_2\subset\C\setminus\Delta$ and every orbit of $G_{s,t}$ passes through $\overline{U}_1\cup \overline{U}_2$ at most once.
The proof is completely similar to Lemma \ref{c:lem:straightening}, we only prove the statements on the Siegel disk of $\widetilde{G}_{s,t}$.

Note that every prepole orbit of $G$ does not pass through $U_1\cup U_2$ since the image of $U_1\cup U_2$ is contained in $\Delta$. The same holds for $G_{s,t}$.
Thus \eqref{eq:two} preserves the entire set $\textup{Prep}(\cdot)$ of prepoles and
\[
 \textup{Prep}(\widetilde{G}_{s,t})=\Phi_{s,t}(\textup{Prep}(G)).
\]
For either the transcendental meromorphic map $\widetilde{G}_{s,t}$ or $G$, the closure of the prepoles in $\C$ is its Julia set in the plane.
Indeed, at a prepole some iterate has a pole and the next has an essential singularity. Conversely, on any disk avoiding all prepoles every iterate is holomorphic and omits the same three distinct prepoles. By Montel's theorem, this disk is contained in the Fatou set.
The straightening map $\Phi_{s,t}$ therefore maps the Julia set of $G$ onto that of $\widetilde{G}_{s,t}$ and maps the Fatou component containing $0$ onto the corresponding component.
Since
\begin{equation}\label{equ:h-s-t}
h_{s,t}:=\Phi_{s,t}\circ h:\D_{r_0}\to\Phi_{s,t}(\Delta)
\end{equation}
with $h_{s,t}'(0)=1$ is the normalized univalent linearizer, we conclude that the conformal radius of the Siegel disk $\Phi_{s,t}(\Delta)$ of $\widetilde{G}_{s,t}$ at $0$ is $r_0$.
\end{proof}

For a transcendental entire function \(f:\C\to\C\), the \textit{growth order} is defined by
\[
\rho(f):=\limsup_{r\to+\infty}
 \frac{\log\log M(f,r)}{\log r},
\]
where $M(f,r)=\sup_{|z|=r}|f(z)|$.
Since the previous two surgeries are only performed in bounded domains, for all sufficiently large $|z|>1$ we have
\[
 \widetilde{G}_{s,t}(z)=(\Phi_{s,t}\circ\Phi)\circ E\circ
                   (\Phi_{s,t}\circ\Phi)^{-1}(z).
\]
Hence the growth order of $ \widetilde{G}_{s,t}$ is also well-defined.
Recall that $\beta\neq 0$ is a fixed small number such that $K(\Phi)<4/3$ (see Lemma \ref{lem:straightening-exp}).

\begin{lem}\label{lem:order-exp}
The growth order of $\widetilde{G}_{s,t}$ satisfies $\rho(\widetilde{G}_{s,t})<2$.
\end{lem}

\begin{proof}
By Lemma \ref{c:lem:straightening-G-s-t}, if $(s,t)$ is in a sufficiently small neighborhood of $(0,0)$, then the dilatation of the quasiconformal mapping $\widetilde{\Phi}_{s,t}:=\Phi_{s,t}\circ\Phi:\EC\to\EC$ satisfies
\begin{equation}
K:=K(\widetilde{\Phi}_{s,t})<(4/3)^2<2.
\end{equation}
By the H\"{o}lder continuity of quasiconformal mappings, there exists $C>1$ such that for all $z\in\C$,
\[
1+|\widetilde{\Phi}_{s,t}(z)|\leq C(1+|z|)^K \text{\quad and\quad} 1+|\widetilde{\Phi}_{s,t}^{-1}(z)|\leq C(1+|z|)^K.
\]
The constant $C>1$ may depend on the particular $(s,t)$, but it is sufficient for estimating the growth order of $\widetilde{G}_{s,t}$.

Note that the exponential map \(E\) has growth order \(1\). For large $|z|>1$, we denote $w:=\widetilde{\Phi}_{s,t}^{-1}(z)$. Then
\begin{equation}
\begin{split}
\log(1+|\widetilde{G}_{s,t}(z)|)=&~\log(1+|\widetilde{\Phi}_{s,t}\circ E(w)|)\leq\log C+K\log(1+|E(w)|)\\
\leq &~\log C+K|w|\leq C'(1+|z|)^K
\end{split}
\end{equation}
for some constant $C'>1$. Thus by definition we have $\rho(\widetilde{G}_{s,t})\leq K<2$.
\end{proof}

We now derive a formula of $\widetilde{G}_{s,t}$ as in the following.

\begin{prop}\label{prop:normal}
There are holomorphic functions $\delta,p,u$ of $(s,t)$ which have no zeros
such that
\begin{equation}\label{eq:normal}
\widetilde{E}_{s,t}(z):=\delta \widetilde{G}_{s,t}(z/\delta)=\lambda(e^z-1)+u R_p(z),
\end{equation}
where
\begin{equation}
 R_p(z)=\frac{p+1}{p^2}(e^z-1)+\frac{e^z}{z-p}+\frac1p.
\end{equation}
\end{prop}

\begin{proof}
By the construction of the two surgeries above, we have the following table:
\begin{table}[htbp]
  \centering
  \renewcommand{\arraystretch}{1.3}
  \begin{tabular}{|c|c|c|c|}
    \hline
   functions & pole & critical points & critical values \\ \hline
    $F$ & $2\pi i$ & $\hat{c}_1=\psi(\beta)$, $\hat{c}_2=\psi(-\beta)$ & $0$, $-4\beta$ \\ \hline
    $G$ & $\Phi(2\pi i)$ & $c_1=\Phi(\hat{c}_1)$, $c_2=\Phi(\hat{c}_2)$ & $v_1=0$, $v_2=\Phi(-4\beta)$ \\ \hline
    $G_{s,t}$ & $\Phi(2\pi i)$ & $c_1$, $c_2$ & $v_1+s$, $v_2+t$ \\ \hline
    $\widetilde{G}_{s,t}$ & $\Phi_{s,t}(\Phi(2\pi i))$ & $\Phi_{s,t}(c_1)$, $\Phi_{s,t}(c_2)$ & $\Phi_{s,t}(v_1+s)$, $\Phi_{s,t}(v_2+t)$ \\ \hline
  \end{tabular}
\end{table}

For fixed $(s,t)$, we denote $\widetilde{G}:=\widetilde{G}_{s,t}$, the pole $\widetilde{p}:=\Phi_{s,t}(\Phi(2\pi i))$ and the critical points $\widetilde{c}_j:=\Phi_{s,t}(c_j)$ with $j=1,2$ for simplicity.
They depend holomorphically on $(s,t)$ and none of them equals $0$.
The function
\[
Y(z):= \frac{(z-\widetilde{p})^2\widetilde{G}'(z)}{(z-\widetilde{c}_1)(z-\widetilde{c}_2)}
\]
extends to an entire function having no zeros. Note that differentiation preserves the growth order (by Cauchy's estimate). By Lemma \ref{lem:order-exp}, the growth order of $Y$ is strictly less than two. By Hadamard's factorization theorem (see e.g., \cite[\S 2.7]{Boa54}) and the fact that $\widetilde{G}'(0)=\lambda$, we have $Y(z)=Ae^{\delta z}$ and
\begin{equation}\label{eq:deriv}
 \widetilde{G}'(z)=A e^{\delta z}\frac{(z-\widetilde{c}_1)(z-\widetilde{c}_2)}{(z-\widetilde{p})^2},\text{\quad where }
 A=\frac{\lambda \widetilde{p}^2}{\widetilde{c}_1\widetilde{c}_2}.
\end{equation}

The residue of $\widetilde{G}'$ at $\widetilde{p}$ is $0$ because $\widetilde{G}'$ is the derivative of a meromorphic function. In \eqref{eq:deriv} the residue is the derivative
of the numerator at $\widetilde{p}$. Thus
\begin{equation}
A e^{\delta \widetilde{p}}\big(\delta(\widetilde{p}-\widetilde{c}_1)(\widetilde{p}-\widetilde{c}_2)+2\widetilde{p}-\widetilde{c}_1-\widetilde{c}_2\big)=0.
\end{equation}
Or equivalently,
\begin{equation}\label{eq:kappa}
\delta=\frac{1}{\widetilde{c}_1-\widetilde{p}}+\frac{1}{\widetilde{c}_2-\widetilde{p}}.
\end{equation}
Thus $\delta$ is holomorphic in the parameters $(s,t)$. By a direct calculation, we have
\[
 \widetilde{G}'(z)=e^{\delta z}\left(A+\frac{\delta B}{z-\widetilde{p}}
                              -\frac{B}{(z-\widetilde{p})^2}\right),
\]
where $B=-A(\widetilde{c}_1-\widetilde{p})(\widetilde{c}_2-\widetilde{p})$. By integration,
\[
 \widetilde{G}(z)=\widetilde{G}_*+e^{\delta z}\left(\frac{A}{\delta}+\frac{B}{z-\widetilde{p}}\right)
\]
for some constant $\widetilde{G}_*$.

Denote $p:=\delta \widetilde{p}$ and $u:=\delta^2B$. Then the scaled map is
\begin{equation}
\delta \widetilde{G}\Big(\frac{z}{\delta}\Big)=\delta \widetilde{G}_*+e^z\left(A+\frac{u}{z-p}\right).
\end{equation}
Since $\widetilde{G}(0)=0$ and $\widetilde{G}'(0)=\lambda$, we have
\begin{equation}
\delta \widetilde{G}_*=-A+u/p\text{\quad and\quad}A=\lambda+u(p+1)/p^2.
\end{equation}
This proves \eqref{eq:normal}.
Moreover, the three parameters $\delta,p,u$ are holomorphic and nonzero by their explicit formulas.
\end{proof}

Moving the critical values independently as in \eqref{eq:two} gives two parameters before the scaling in \eqref{eq:normal}.
In the following we show that this scaling does not collapse the two-dimensional family to a (one-dimensional) curve.

\begin{lem}\label{lem:rank}
The holomorphic parameter map
\[
 \Theta(s,t):=(p(s,t),u(s,t)),
\]
where $(s,t)$ lies in a small bidisk about $(0,0)$, has complex rank two at some point $(s_0,t_0)$ of the parameter bidisk.
\end{lem}

\begin{proof}
Assume that $\Theta$ is constant along a holomorphic disk of parameters. This means that there exists a holomorphic map $\tau\mapsto(s(\tau),t(\tau))$ defined from a disk $D$ in $\C$ into
the parameter bidisk such that $\Theta(s(\tau),t(\tau))$ is constant. In the following we prove that both $s(\tau)$ and $t(\tau)$ are constant.

By Proposition \ref{prop:normal}, the normalized map $\widetilde{E}_{s,t}$ is fixed, i.e., it is independent of $(s,t)=(s(\tau),t(\tau))$.
By \eqref{equ:h-s-t}, the normalized linearizer of the Siegel disk of $\widetilde{E}_{s,t}$ is
\begin{equation}\label{eq:hhat}
 H(\zeta)=\delta\Phi_{s,t}\bigl(h(\zeta/\delta)\bigr), \text{\quad where }
 |\zeta|<|\delta|r_0.
\end{equation}
In particular its conformal radius $|\delta|r_0$ is fixed. Since $\delta$ is holomorphic, constancy of its modulus forces $\delta$ to be constant on the disk $D$.

Note that the two labeled critical values of $\widetilde{E}_{s,t}$ are
\begin{equation}\label{equ:v1v2}
\widetilde{v}_1=\delta\Phi_{s,t}(v_1+s) \text{\quad and\quad}\widetilde{v}_2=\delta\Phi_{s,t}(v_2+t).
\end{equation}
They vary continuously in a two-point set, so each of them is constant and contained in the Siegel disk of $\widetilde{E}_{s,t}$.
By the uniqueness of the normalized linearizer, $H$ is fixed. Hence by \eqref{eq:hhat} and \eqref{equ:v1v2}, we have
\[
 H^{-1}(\widetilde{v}_1)=\delta h^{-1}(v_1+s) \text{\quad and\quad}
 H^{-1}(\widetilde{v}_2)=\delta h^{-1}(v_2+t).
\]
Thus $s$ and $t$ are constant. Therefore, no fiber of $\Theta$ contains a nonconstant holomorphic disk.

If the maximal rank of $\Theta$ were less than two, then the rank of $\Theta$ would be constant in a neighborhood of a point of maximal rank.
However, the holomorphic constant-rank theorem would then give a positive-dimensional local fiber, which contradicts what we have just proved.
\end{proof}

\subsection{Proof of Theorem \ref{thm:unif-Siegel-exp}}

By Lemma \ref{lem:rank} and the inverse function theorem, $\Theta$
maps a neighborhood of a regular point (i.e., where $\Theta$ has complex rank two) biholomorphically onto an open
set $W\subset\C^2$. Shrink the neighborhood so that $|\delta|\ge \kappa>0$ for a constant $\kappa>0$.
By \eqref{eq:hhat}, all maps $z\mapsto\lambda(e^z-1)+u R_p(z)$ with $(p,u)\in W$ have normalized univalent linearizers on $\D_{\kappa r_0}$, where $R_p$ is the meromorphic function in Proposition \ref{prop:normal}.

Choose $(p_0,u_0)\in W$ with $p_0\ne-2$. This is possible since $W$ is open, and $p_0\ne0$ automatically. For all sufficiently small $t$, we have $(p_0,u_0+t)\in W$. The slice
\[
 \widetilde{E}_t(z)=\lambda(e^z-1)+(u_0+t)R_{p_0}(z)
\]
is therefore uniformly linearizable. This proves Theorem \ref{thm:unif-Siegel-exp}.
\hfill$\square$

\bibliographystyle{amsalpha}
\bibliography{E:/Latex-model/Ref1}

\providecommand{\bysame}{\leavevmode\hbox to3em{\hrulefill}\thinspace}
\providecommand{\MR}{\relax\ifhmode\unskip\space\fi MR }
\providecommand{\MRhref}[2]{%
  \href{http://www.ams.org/mathscinet-getitem?mr=#1}{#2}
}
\providecommand{\href}[2]{#2}
\begin{thebibliography}{ABC04}

\bibitem[AB60]{AB60}
L.~Ahlfors and L.~Bers, \emph{Riemann's mapping theorem for variable metrics},
  Ann. of Math. (2) \textbf{72} (1960), 385--404.

\bibitem[ABC04]{ABC04}
A.~Avila, X.~Buff, and A.~Ch{\'{e}}ritat, \emph{Siegel disks with smooth
  boundaries}, Acta Math. \textbf{193} (2004), no.~1, 1--30.

\bibitem[BC04]{BC04}
X.~Buff and A.~Ch{\'{e}}ritat, \emph{Upper bound for the size of quadratic
  {S}iegel disks}, Invent. Math. \textbf{156} (2004), no.~1, 1--24.

\bibitem[BC06]{BC06}
\bysame, \emph{The {B}rjuno function continuously estimates the size of
  quadratic {S}iegel disks}, Ann. of Math. (2) \textbf{164} (2006), no.~1,
  265--312.

\bibitem[BC11]{BC11}
\bysame, \emph{A new proof of a conjecture of {Y}occoz}, Ann. Inst. Fourier
  (Grenoble) \textbf{61} (2011), no.~1, 319--350.

\bibitem[BCR26]{BCR26}
X.~Buff, A.~Ch{\'{e}}ritat, and P.~Roesch, \emph{Biggest bounded type {S}iegel
  disks of monic polynomials include those that stick to all critical points},
  arXiv: 2606.24833, 2026.

\bibitem[BF10]{BF10}
R.~Berenguel and N.~Fagella, \emph{An entire transcendental family with a
  persistent {S}iegel disc}, J. Difference Equ. Appl. \textbf{16} (2010),
  no.~5-6, 523--553.

\bibitem[BF14]{BF14a}
B.~Branner and N.~Fagella, \emph{Quasiconformal surgery in holomorphic
  dynamics}, Cambridge Studies in Advanced Mathematics, vol. 141, Cambridge
  University Press, Cambridge, 2014.

\bibitem[BH89]{BH89}
D.~A. Brannan and W.~K. Hayman, \emph{Research problems in complex analysis},
  Bull. London Math. Soc. \textbf{21} (1989), no.~1, 1--35.

\bibitem[Boa54]{Boa54}
R.~P. Boas, Jr., \emph{Entire functions}, Academic Press, Inc., New York, 1954.

\bibitem[Brj71]{Brj71}
A.~D. Brjuno, \emph{Analytic form of differential equations. {I}, {II}}, Trudy
  Moskov. Mat. Ob\v{s}\v{c}. \textbf{25} (1971), 119--262; ibid. \textbf{26}
  (1972), 199--239.

\bibitem[CC15]{CC15}
D.~Cheraghi and A.~Ch\'{e}ritat, \emph{A proof of the {M}armi-{M}oussa-{Y}occoz
  conjecture for rotation numbers of high type}, Invent. Math. \textbf{202}
  (2015), no.~2, 677--742.

\bibitem[Ch{\'{e}}04]{Che04}
A.~Ch{\'{e}}ritat, \emph{Nouvelle preuve d'un th\'{e}or\`eme de {Y}occoz}, C.
  R. Math. Acad. Sci. Paris \textbf{338} (2004), no.~4, 301--304.

\bibitem[Ch{\'{e}}06]{Che06b}
\bysame, \emph{Parabolic explosion and the size of {S}iegel disks in the
  quadratic family}, Dynamics on the {R}iemann sphere, Eur. Math. Soc.,
  Z\"{u}rich, 2006, pp.~89--96.

\bibitem[Che19]{Che19}
D.~Cheraghi, \emph{Typical orbits of quadratic polynomials with a neutral fixed
  point: non-{B}rjuno type}, Ann. Sci. \'{E}c. Norm. Sup\'{e}r. (4) \textbf{52}
  (2019), no.~1, 59--138.

\bibitem[CN21]{CN21}
W.~Cui and H.~Nie, \emph{Siegel disks of the tangent family}, Ann. Fenn. Math.
  \textbf{46} (2021), no.~1, 593--600.

\bibitem[DK88]{DK88}
R.~L. Devaney and L.~Keen, \emph{Dynamics of tangent}, Dynamical systems
  ({C}ollege {P}ark, {MD}, 1986--87), Lecture Notes in Math., vol. 1342,
  Springer, Berlin, 1988, pp.~105--111.

\bibitem[DL24]{DL24}
D.~Dudko and M.~Lyubich, \emph{Uniform a priori bounds for neutral
  renormalization}, arXiv: 2210.09280v2, 2024.

\bibitem[DLZ26]{DLZ26}
D.~Dudko, Y.~Luo, and R.~Zhang, \emph{Multicritical pseudo-{S}iegel bounds and
  the optimality of the {B}rjuno condition for all neutral polynomials}, arXiv:
  2610.37468, 2026.

\bibitem[Dou87]{Dou87}
A.~Douady, \emph{Disques de {S}iegel et anneaux de {H}erman}, Bourbaki seminar,
  {V}ol. 1986/87, Ast\'{e}risque, no. 152-153, Soc. Math. France, Paris, 1987,
  pp.~151--172.

\bibitem[DS02]{DS02}
P.~Dom{\'{\i}}nguez and G.~Sienra, \emph{A study of the dynamics of
  {$\lambda\sin z$}}, Internat. J. Bifur. Chaos Appl. Sci. Engrg. \textbf{12}
  (2002), no.~12, 2869--2883.

\bibitem[Gey01]{Gey01}
L.~Geyer, \emph{Siegel discs, {H}erman rings and the {A}rnold family}, Trans.
  Amer. Math. Soc. \textbf{353} (2001), no.~9, 3661--3683.

\bibitem[Gey08]{Gey08}
\bysame, \emph{Smooth {S}iegel disks without number theory}, Math. Proc.
  Cambridge Philos. Soc. \textbf{144} (2008), no.~2, 439--442.

\bibitem[Gey19]{Gey19}
\bysame, \emph{Linearizability of saturated polynomials}, Indiana Univ. Math.
  J. \textbf{68} (2019), no.~5, 1551--1578.

\bibitem[Gey26]{Gey26}
\bysame, \emph{Brjuno optimality and small cycles for rational maps and
  structurally finite entire functions}, arXiv: 2612.29380, 2026.

\bibitem[Her85]{Her85}
M.~R. Herman, \emph{Are there critical points on the boundaries of singular
  domains?}, Comm. Math. Phys. \textbf{99} (1985), no.~4, 593--612.

\bibitem[Oku01]{Oku01}
Y.~Okuyama, \emph{Non-linearizability of {$n$}-subhyperbolic polynomials at
  irrationally indifferent fixed points}, J. Math. Soc. Japan \textbf{53}
  (2001), no.~4, 847--874.

\bibitem[Oku05]{Oku05}
\bysame, \emph{Linearization problem on structurally finite entire functions},
  Kodai Math. J. \textbf{28} (2005), no.~2, 347--358.

\bibitem[P{\'{e}}r93]{Per93}
R.~P{\'{e}}rez{-Marco}, \emph{Sur les dynamiques holomorphes non
  lin\'{e}arisables et une conjecture de {V}. {I}. {A}rnold}, Ann. Sci.
  \'{E}cole Norm. Sup. (4) \textbf{26} (1993), no.~5, 565--644.

\bibitem[P{\'{e}}r01]{Per01}
\bysame, \emph{Total convergence or general divergence in small divisors},
  Comm. Math. Phys. \textbf{223} (2001), no.~3, 451--464.

\bibitem[Ran95]{Ran95}
T.~Ransford, \emph{Potential theory in the complex plane}, London Mathematical
  Society Student Texts, vol.~28, Cambridge University Press, Cambridge, 1995.

\bibitem[Rem03]{Rem03}
L.~Rempe, \emph{Dynamics of exponential maps}, Thesis (Ph.D.)--der
  Christian-Albrechts-Universit\"{a}t zu Kiel, 2003.

\bibitem[Rem04]{Rem04}
\bysame, \emph{On a question of {H}erman, {B}aker and {R}ippon concerning
  {S}iegel disks}, Bull. London Math. Soc. \textbf{36} (2004), no.~4, 516--518.

\bibitem[Rem08]{Rem08}
\bysame, \emph{Siegel disks and periodic rays of entire functions}, J. Reine
  Angew. Math. \textbf{624} (2008), 81--102.

\bibitem[Rip94]{Rip94}
P.~J. Rippon, \emph{On the boundaries of certain {S}iegel discs}, C. R. Acad.
  Sci. Paris S\'{e}r. I Math. \textbf{319} (1994), no.~8, 821--826.

\bibitem[R{\"{u}}s67]{Rus67}
H.~R{\"{u}}ssmann, \emph{\"{U}ber die {I}teration analytischer {F}unktionen},
  J. Math. Mech. \textbf{17} (1967), 523--532.

\bibitem[Shi87]{Shi87}
M.~Shishikura, \emph{On the quasiconformal surgery of rational functions}, Ann.
  Sci. \'{E}cole Norm. Sup. (4) \textbf{20} (1987), no.~1, 1--29.

\bibitem[Sie42]{Sie42}
C.~L. Siegel, \emph{Iteration of analytic functions}, Ann. of Math. (2)
  \textbf{43} (1942), 607--612.

\bibitem[Yoc95]{Yoc95}
J.-C. Yoccoz, \emph{Th\'{e}or\`eme de {S}iegel, nombres de {B}runo et
  polyn\^{o}mes quadratiques}, Ast\'{e}risque (1995), no.~231, 3--88.

\bibitem[YZZ25]{YZZ25}
F.~Yang, G.~Zhang, and Y.~Zhang, \emph{Local connectivity of {J}ulia sets of
  some transcendental entire functions with {S}iegel disks}, arXiv: 2505.04944,
  2025.

\bibitem[Zha05]{Zha05}
G.~Zhang, \emph{On the dynamics of {$e^{2\pi i\theta}\sin(z)$}}, Illinois J.
  Math. \textbf{49} (2005), no.~4, 1171--1179.

\bibitem[Zha16]{Zha16}
\bysame, \emph{On {PZ} type {S}iegel disks of the sine family}, Ergodic Theory
  Dynam. Systems \textbf{36} (2016), no.~3, 973--1006.

\end{thebibliography}

\end{document}